\documentclass[12pt,oneside,english]{amsart}
\usepackage[T1]{fontenc}
\usepackage[latin9]{inputenc}
\usepackage{geometry}
\usepackage{enumitem}
\usepackage{mathrsfs}
\usepackage{amstext}
\usepackage{amsthm}
\usepackage{amssymb}

\usepackage[svgnames]{xcolor}
\usepackage[bookmarksnumbered=true]{hyperref} 
\hypersetup{
	colorlinks = true,
	linkcolor = Blue,
	anchorcolor = blue,
	citecolor = Green,
	filecolor = blue,
	urlcolor = FireBrick
}
\usepackage{bbm}
\usepackage{comment}
\usepackage{cancel}
\usepackage{float} 

\usepackage{nameref}

\usepackage{orcidlink}

\usepackage{aliascnt}
\usepackage[nameinlink]{cleveref}
\usepackage{subcaption} 

\makeatletter
\numberwithin{equation}{section}
\numberwithin{figure}{section}

\theoremstyle{plain}
\newtheorem{theorem}{Theorem}[section]

\theoremstyle{definition}
\newaliascnt{definition}{theorem}

\aliascntresetthe{definition}
\crefname{definition}{Definition}{Definitions}

\theoremstyle{definition}
\newaliascnt{question}{theorem}

\aliascntresetthe{question}
\crefname{question}{Question}{Questions}

\theoremstyle{definition}
\newaliascnt{remark}{theorem}
\newtheorem{remark}[remark]{Remark}
\aliascntresetthe{remark}
\crefname{remark}{Remark}{Remarks}

\theoremstyle{plain}
\newaliascnt{corollary}{theorem}
\newtheorem{corollary}[corollary]{Corollary}
\aliascntresetthe{corollary}
\crefname{corollary}{Corollary}{Corollaries}

\theoremstyle{plain}
\newaliascnt{lemma}{theorem}
\newtheorem{lemma}[lemma]{Lemma}
\aliascntresetthe{lemma}
\crefname{lemma}{Lemma}{Lemmas}

\theoremstyle{plain}
\newaliascnt{proposition}{theorem}

\aliascntresetthe{proposition}
\crefname{proposition}{Proposition}{Propositions}

\theoremstyle{definition}
\newaliascnt{example}{theorem}

\aliascntresetthe{example}
\crefname{example}{Example}{Examples}

\theoremstyle{definition}
\newaliascnt{assumption}{theorem}
\newtheorem{assumption}[assumption]{Assumption}
\aliascntresetthe{assumption}
\crefname{assumption}{Assumption}{Assumptions}

\theoremstyle{definition}
\newaliascnt{problem}{theorem}

\aliascntresetthe{problem}
\crefname{problem}{Problem}{Problems}

\newtheorem*{definition*}{Definition}
\newtheorem*{proposition*}{Proposition} 
\newtheorem*{remark*}{Remark}
\newtheorem*{example*}{Example}
\newtheorem*{problem*}{Problem}
\newtheorem*{question*}{Question}
\newtheorem*{theorem*}{Theorem}
\newtheorem*{lemma*}{Lemma}
\newtheorem*{corollary*}{Corollary}
\newtheorem*{Acknowledgments*}{Acknowledgments}

\renewenvironment{proof}[1][\proofname]{\medskip \noindent {\bfseries #1. }}{\hfill \qedsymbol\medskip}

\newlist{casenv}{enumerate}{4}
\setlist[casenv]{leftmargin=*,align=left,widest={iiii}}
\setlist[casenv,1]{label={{\itshape\ \casename} \arabic*.},ref=\arabic*}
\setlist[casenv,2]{label={{\itshape\ \casename} \roman*.},ref=\roman*}
\setlist[casenv,3]{label={{\itshape\ \casename\ \alph*.}},ref=\alph*}
\setlist[casenv,4]{label={{\itshape\ \casename} \arabic*.},ref=\arabic*}
\setitemize{leftmargin=*, align=left}
\providecommand{\casename}{Case}

\renewenvironment{proof}[1][\proofname]{\medskip \noindent {\bfseries #1. }}{\hfill \qedsymbol \medskip} 

\usepackage{babel}

\MakeRobust{\ref}
\newcommand{\labeltext}[2]{
\@bsphack
\csname phantomsection\endcsname
\def\@currentlabel{#1}{\label{#2}}
\@esphack
}

\DeclareRobustCommand{\SkipTocEntry}[5]{}

\newcommand{\mR}{\mathbb{R}}   
\newcommand{\mN}{\mathbb{N}}   
\newcommand{\mP}{\mathbb{P}}   

\newcommand{\rmd}{\mathrm{d}} 
\newcommand{\mL}{\mathcal{L}} 

\newcommand{\bbE}{\mathbb{E}}

\newcommand{\abs}[1]{\lvert #1 \rvert}  

\DeclareRobustCommand{\SkipTocEntry}[5]{}

\makeatother

\begin{document}
\title[On the identification of the V-o-V]{On the identification of the variation of the volatility process from European option prices}

\author[P. E. Kow]{Pu Ern Kow\,\orcidlink{0009-0003-0084-5580}}
\address{Institute of Mathematical Sciences, University of Malaya, 50603 Kuala Lumpur, Malaysia}
\email{23067429@siswa.um.edu.my}

\author[P.-Z. Kow]{Pu-Zhao Kow\,\orcidlink{0000-0002-2990-3591}}
\address{Department of Mathematical Sciences, National Chengchi University, Taipei 116, Taiwan \& Kanazawa University, Kakuma, 920-1192 Kanazawa, Japan}
\email{pzkow@g.nccu.edu.tw}

\begin{abstract}
This paper studies the inverse problem of identifying the dynamics of a volatility process in a financial market from the prices of European options. We model the instantaneous volatility as a stochastic process rather than as a deterministic coefficient, as in the classical Black-Scholes model framework. 
By exploiting the unique continuation property for backward parabolic equations, we establish the unique identifiability of the diffusion coefficient from option prices when the correlation coefficient vanishes. 
\end{abstract}

\date{\today}

\maketitle

\begin{sloppypar}

\addtocontents{toc}{\SkipTocEntry}
\subsection*{Acknowledgments} 

P.-Z. Kow was supported by the National Science and Technology Council of Taiwan (NSTC 112-2115-M-004-004-MY3, NSTC 115-2628-M-004-001), and by the National Center for Theoretical Sciences of Taiwan.  

\tableofcontents

\section{Introduction\label{sec:Introduction}}

The Black-Scholes model, introduced in 1973, assumes that the underlying asset has constant volatility, leading to a closed-form formula for European option prices \cite{black1973pricing}. In 1994, Dupire introduced a continuous local-volatility framework through the Dupire equation, while Derman and Kani developed a discrete local-volatility model \cite{Dupire1994BS,derman1994riding}. For further discussions of the Black-Scholes model and its extensions, we refer to \cite{cox1975notes,DH14BlackScholes,ET09BlackScholes}. We also mention the survey by Baumeister (2013) \cite{Baumeister2013Finance}, which reviews mathematical and computational approaches to inverse problems in finance. More recently, in \cite{KK26BSBayesian}, we employed an existing infinite-dimensional (functional) Bayesian framework to establish a rigorous recovery result for time-dependent volatility from randomly sampled option prices. 

However, the constant volatility assumption is often at odds with empirical evidence.
As a result, market volatility is often modeled as evolving stochastically over time \cite{derman2016volatility}. 
To account for this behavior, \cite{heston1993closed} proposed a stochastic volatility model in which volatility follows a mean-reverting square-root process. Subsequent work has generalized this framework by allowing more flexible specifications of the volatility dynamics. For example, \cite{wu2012warrant} considered alternative diffusion structures, leading to the generalized auto-regressive conditional heteroskedasticity (GARCH) diffusion model. In this paper, we consider a more general framework in which the diffusion of the volatility process is an arbitrary function of the instantaneous volatility. For further financial interpretations, we refer the reader to \Cref{sec:financial-interpretations}.

We consider a stochastic volatility framework in which the underlying asset price process $(X_{\tau})$ and its instantaneous variance process $(Y_{\tau})$ evolve according to the following system of stochastic differential equations (SDEs) 
\begin{subequations} \label{eq:sde}
\begin{align}
\rmd X_{\tau} & = r X_{\tau} \rmd\tau + \sqrt{Y_{\tau}} X_{\tau} \rmd W_{\tau}^{1}, \label{eq:asset-price-sde} \\
\rmd Y_{\tau} & = \kappa(\theta - Y_{\tau}) \rmd\tau + f(Y_{\tau}) \rmd W_{\tau}^{2}, \label{eq:CIR-model} \\
\rho \rmd\tau  & = \rmd W_{\tau}^{1} \rmd W_{\tau}^{2}, 
\end{align} 
\end{subequations} 
where $r\in\mR$ is the risk-free interest rate, $\kappa>0$ and $\theta>0$ are the mean-reversion parameters of the variance process, $f=f(y)>0$ is a general diffusion coefficient, and $W_t^1$, $W_t^2$ are correlated Brownian motions with correlation coefficient $\rho \in (-1,1)$. We note that the choice $f(y) = \xi\sqrt{y}$ corresponds to the classical Cox-Ingersoll-Ross (CIR) model.

\begin{assumption}\label{assu:Feller} 
Suppose that $f^{2}$ and the function $y\mapsto\sqrt{y}f(y)$ belong to $C_{\rm loc}^{1,\beta}([0,\infty))$ for some $0<\beta<1$, that there exists a constant $C>0$ such that 
\begin{equation*}
f(y)\le C(1+y) \quad \text{for all $y\ge0$,}
\end{equation*}
and that $f(0)=0$. 
\end{assumption} 

Under these assumptions, the standing assumptions in \cite[Standing Assumption~2.1]{BKX12HestonProof} are satisfied, and therefore \eqref{eq:CIR-model} admits a unique nonexplosive and nonnegative strong solution $Y_{\tau}$ with $Y_{t}=y$. 

Let $\Phi:
[0,\infty)\rightarrow[0,\infty)$ be a continuous payoff function of at most linear growth, that is, there exists a constant $M>0$ such that 
\begin{equation*}
\Phi(x) \le M(1+x) \quad \text{for all $x\ge0$.} 
\end{equation*}
The price at time $t$ of an option with maturity $T$ and payoff $\Phi(X_{T})$ is given by $v(t,X_{t},Y_{t})$, where 
\begin{equation}
v(t,x,y) = e^{-r(T-t)}\bbE_{t,x,y}\left[ \Phi(X_{T}) \right] \label{eq:Feynman-Kac} 
\end{equation} 
and $\bbE_{t,x,y}$ denotes the expectation with respect to the `risk-neural' measure, conditional on $(X_{t},Y_{t})=(x,y)$. By \cite[Lemma~4.2]{BKX12HestonProof}, the function $v$ defined in \eqref{eq:Feynman-Kac} belongs to 
\begin{equation*}
C_{\rm loc}^{0}([0,T]\times[0,\infty)\times[0,\infty)) \cap C_{\rm loc}^{1,2,2}((0,T)\times(0,\infty)\times(0,\infty)), 
\end{equation*}
and, by \cite[Theorems~2.8 and 2.9]{BKX12HestonProof}, it is the minimal solution to the PDE 
\begin{subequations} \label{eq:pde-well-posed} 
\begin{equation} \label{eq:pde}
\partial_t v + rx\partial_x v + \frac{1}{2}yx^2\partial^2_x v + \kappa(\theta-y) \partial_y v + \frac{1}{2}f(y)^{2}\partial^2_y v + \rho x\sqrt{y}f(y)\partial_x\partial_y v - rv = 0,
\end{equation}
for all $(t,x,y)\in(0,T)\times(0,\infty)\times(0,\infty)$ and 
\begin{equation}
v(T,x,y)=\Phi(x) \quad \text{for all $(x,y)\in[0,\infty)\times[0,\infty)$.} \label{eq:pay-off} 
\end{equation} 
\end{subequations} 
For a formal derivation of a PDE of similar form that incorporates a risk premium, we refer to \Cref{sec:financial-interpretations}.

\begin{remark}\label{rem:bound-x} 
It is particularly interesting to consider the case $\Phi(x)=x$. In this case, $v(t,x,y)=x$ is readily verified to be a solution to \eqref{eq:pde}. Hence, by the minimality of the particular solution given by the Feynman-Kac formula \eqref{eq:Feynman-Kac}, we obtain 
\begin{equation*}
e^{-r(T-t)}\bbE_{t,x,y}X_{T}\le x \quad \text{for all $(t,x,y)\in[0,T]\times[0,\infty)\times[0,\infty)$.}
\end{equation*}
\end{remark} 

In addition, let $h$ denote the smallest nonnegative, nondecreasing, concave function\footnote{It is clear that $h(x)\le M(1+x)$ for all $x\ge0$.} that dominates $\Phi$. Then the following statements hold: 
\begin{enumerate} 
\renewcommand{\labelenumi}{\theenumi}
\renewcommand{\theenumi}{\rm (\alph{enumi})} 
\item If $\Phi$ has strictly sublinear growth (for example, $\Phi(x)=(K-x)_{+}$, corresponding to a put option with strike price $K>0$), then the function $v$ defined in \eqref{eq:Feynman-Kac} is the unique solution to \eqref{eq:pde-well-posed} satisfying the growth bound imposed by $h$. 
\item If $\Phi$ has linear growth (for example, $\Phi(x)=(x-K)_{+}$, corresponding to a call option with strike price $K\ge0$), then the function $v$ defined in \eqref{eq:Feynman-Kac} is the unique solution to \eqref{eq:pde-well-posed} satisfying the growth bound imposed by $h$ if and only if the asset price process $(X_{\tau})$ is a martingale.  
\end{enumerate}
We note that the well-posedness of \eqref{eq:pde-well-posed} was also studied in \cite{ET10HestonProof}, under stronger differentiability assumptions on $\Phi$.

Rewrite \eqref{eq:pde} as a quadratic equation: 
\begin{equation} 
\begin{aligned}
& \left( f(y) + \frac{\rho x\sqrt{y}\partial_x\partial_y v}{\partial^2_y v} \right)^{2} \\
&\quad = \left(\frac{\rho x\sqrt{y}\partial_x\partial_y v}{\partial^2_y v}\right)^{2} - \frac{2\partial_t v + 2rx\partial_x v + yx^2\partial^2_x v + 2\kappa(\theta-y)\partial_y v - 2rv}{\partial^2_y v}, 
\end{aligned}  \label{eq:quadratic-equation}
\end{equation} 
which has two roots: 
\begin{equation*}
f(y) = \sqrt{\Xi[\rho](t,x,y)} - \frac{\rho x\sqrt{y}\partial_x\partial_y v}{\partial^2_y v}  \quad \text{or} \quad f(y) = - \sqrt{\Xi[\rho](t,x,y)} - \frac{\rho x\sqrt{y}\partial_x\partial_y v}{\partial^2_y v}
\end{equation*}
in $\{\partial_{y}^{2}v\neq 0\}$, where 
\begin{equation*}
\Xi[\rho](t,x,y) := \left(\frac{\rho x\sqrt{y}\partial_x\partial_y v}{\partial^2_y v}\right)^{2} - \frac{2\partial_t v + 2rx\partial_x v + yx^2\partial^2_x v + 2\kappa(\theta-y)\partial_y v - 2rv}{\partial^2_y v} \ge 0. 
\end{equation*}
Assuming $\rho=0$ (for simplicity), the diffusion coefficient $f=f(y)>0$ can be formally recovered from the option price $v$ using the formula 
\begin{equation} 
f(y) = \Xi[0](t,x,y) \equiv \left| \frac{2\partial_t v + 2rx\partial_x v + yx^2\partial^2_x v + 2\kappa(\theta-y)\partial_y v - 2rv}{\partial^2_y v} \right|^{\frac{1}{2}} \label{eq:quadratic-solution}
\end{equation} 
in $\{\partial_{y}^{2}v\neq 0\}$.

\section{Main results} 

Although \eqref{eq:quadratic-solution} provides a formal representation of the inverse problem, the set $\{\partial_y^2 v=0\}$ may not be empty, see \Cref{sec:numerical} below. Using the unique continuation property for backward parabolic/caloric equations (see, e.g., \cite{EFV2006DoublingCaloric}), we can prove the following theorem. 

\begin{theorem} \label{eq:dvdy2}
Suppose that the diffusion coefficient $f=f(y)>0$ satisfies \Cref{assu:Feller}. Let $v$ denote the function \eqref{eq:Feynman-Kac} with $\Phi(x)=(K-x)_{+}$ for some $K>0$. If $\rho=0$, then the interior of the set $\{\partial^2_y v = 0\}$ in $(0,T)\times(0,\infty)\times(0,\infty)$ is empty. The same conclusion holds if $f\in C^{2}((0,\infty))$ and 
\begin{equation}
g(y) = \frac{1}{4}\rho y^{-\frac{3}{2}}f(y) - \rho y^{-\frac{1}{2}}f'(y) - \rho\sqrt{y}f''(y)  \label{eq:aux-g}
\end{equation}
is nowhere constant on $(0,\infty)$. 
\end{theorem} 

\begin{example*}
If $\rho\neq 0$ and $f(y)=\xi y^{\alpha}$ for $\alpha\in(\frac{1}{2},1]$, then $g$ is nowhere constant on $(0,\infty)$. 
\end{example*}

Let $\rho=0$ and $y_{0}>0$. We now want to recover $f(y_{0})$ for the case when $\partial^2_y v(t_{0},x_{0},y_{0})=0$ for some $(t_{0},x_{0})\in(0,T)\times(0,\infty)$. \Cref{eq:dvdy2} implies that there exists a sequence 
\begin{equation*}
\{(t_{j},x_{j},y_{j})\}_{j\in\mN}\subset\{\partial_{y}^{2}v\neq 0\} \quad \text{such that} \quad \lim_{j\rightarrow\infty}(t_{j},x_{j},y_{j}) = (t_{0},x_{0},y_{0}). 
\end{equation*}
By the continuity of $f$, \eqref{eq:quadratic-solution} implies 
\begin{equation*}
f(y_{0}) = \lim_{j\rightarrow\infty} \Xi[0](t_{j},x_{j},y_{j}). 
\end{equation*}
Our main result follows as a corollary of \Cref{eq:dvdy2}. 

\begin{corollary}\label{cor:IP}
Suppose that all assumptions corresponding to the case $\rho=0$ in \Cref{eq:dvdy2} hold. Then, for each $y_{0}\in(0,\infty)$, the diffusion coefficient $f(y_{0})>0$ can be uniquely recovered from the option prices 
\begin{equation*}
\left\{ v(t,x,y) : t\in(t_{1},t_{2}), x\in(x_{1},x_{2}), y\in(y_{1},y_{2}) \right\} 
\end{equation*}
for any $0\le t_{1}<t_{2}\le T$, $0\le x_{1} < x_{2} \le \infty$ and $0\le y_{1} < y_{0} <y_{2} \le \infty$. 
\end{corollary}

However, \Cref{eq:dvdy2} does not rule out the possibility that the set $\{\partial^2_y v = 0\}$ contains the plane 
\begin{equation*}
(0,T) \times (0,\infty) \times \{y_{0}\}. 
\end{equation*}
Consequently, the reconstruction may become severely unstable when $\partial_{y}^{2}v$ is small. 
We also remind the reader that \Cref{cor:IP} \emph{does not guarantee} that $f(y_{0})$ can be recovered through \eqref{eq:quadratic-solution} from the measurements 
\begin{equation*}
\left\{ v(t,x,y_{0}) , \partial_{y}v(t,x,y_{0}), \partial_{y}^{2}v(t,x,y_{0}) : t\in(t_{1},t_{2}), x\in(x_{1},x_{2}) \right\} 
\end{equation*} 
for any $0\le t_{1}<t_{2}\le T$ and $0\le x_{1} < x_{2} \le \infty$. 

\section{Numerical simulations\label{sec:numerical}} 

We perform a numerical simulation to verify that the set $\{\partial_{y}^{2}v(t_0,\cdot)=0\}$ is nonempty, using the Euler-Maruyama method. 
In \cite{Maruyama1955}, Maruyama established the convergence of Euler-type finite-difference approximations for SDEs. The resulting numerical scheme is now commonly known as the Euler-Maruyama method, see, e.g., the monograph \cite{KP1992NumericalSDE} for a general exposition. A higher-order refinement was subsequently introduced by Mil'shtein in \cite{mil1975approximate}.

The parameters used are 
\begin{equation*} 
r = 0.03, \quad \kappa = 2.0, \quad \theta = 0.5, \quad f(y) = \sqrt{y} / 2, \quad \rho = 0
\end{equation*} 
with maturity $T = 1$ and initial time $t_0 = 0$. 
We discretize the time interval $[t_0,T]$ into $n$ uniform steps with step size $\tau := (T-t_0)/n$. 
Using the Euler-Maruyama method described above, the stochastic processes in \eqref{eq:sde} are approximated by 
\begin{equation*}
\left \{
\begin{aligned}
x^{(m)}_{i+1} &= \left( x^{(m)}_i + r x^{(m)}_i \tau + \sqrt{y^{(m)}_i}\, x^{(m)}_i \sqrt{\tau}\, Z^{(m)}_{1,i} \right)_+, \\
y^{(m)}_{i+1} &= \left( y^{(m)}_i + \kappa(\theta - y^{(m)}_i)\tau + f(y^{(m)}_i)\sqrt{\tau}\, Z^{(m)}_{2,i} \right)_{+},
\end{aligned}
\right.
\end{equation*}
where $t_{+}=\max\{t,0\}$ for all $t\in\mR$, $Z^{(m)}_{1,i}$ and $Z^{(m)}_{2,i}$ are standard normal random variables with correlation $\rho$. Here, $x^{(m)}_i$ and $y^{(m)}_i$ denote the $m^{\rm th}$ simulated asset price and variance at time $t_i = t_0 + i\tau$, respectively. 
In view of the Feynman-Kac formula \eqref{eq:Feynman-Kac}, the option value $v$ admits the following approximation: 
\begin{equation*} 
v_{\rm EM}(t_0,x,y) = \frac{1}{M} \sum_{m=1}^M \Phi(x_n^{(m)}),
\end{equation*} 
where $M$ denotes the number of simulated paths and $\Phi(\cdot)$ denotes the payoff function.

In our numerical simulation, we consider put option with payoff $K=1$, i.e. $\Phi(x)=(1-x)_{+}$. 
The second-order derivative $\partial^2_y v(t_0,x,y)$ is estimated numerically using a finite difference approximation with respect to the initial variance $y$. Specifically, for a small perturbation $h>0$,
\begin{equation} \label{eq:finite-difference}
\partial^2_y v(t_0,x,y) \approx \frac{v_{\rm EM}(t_0,x,y+h) - 2v_{\rm EM}(t_0,x,y) + v_{\rm EM}(t_0,x,y-h)}{h^2}.
\end{equation}
Each term on the right-hand side is computed by Monte Carlo simulation using the same discretization scheme, with common random numbers applied to reduce variance.

We present the numerical results, with $(n,M,h)=(100,50000,0.04)$, in \Cref{fig:second-derivative-surface} below, which demonstrate that the set $\{\partial_{y}^{2}v(t_0,\cdot)=0\}$ is not empty. In particular, we observe that this set consists of two curves in the $(x,y)$ plane. This behavior reflects the vanishing of the effective diffusion in the variance process and its influence on higher-order sensitivity with respect to the initial variance level $y$. 

\begin{figure}[H]
\centering
\includegraphics[width=0.48\textwidth]{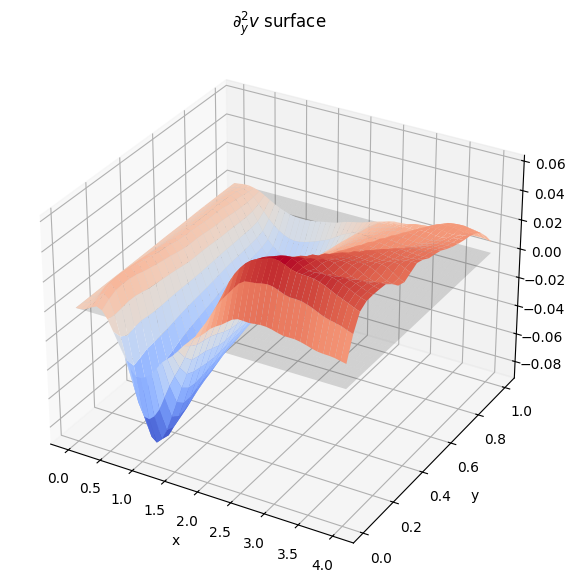} \hfill \includegraphics[width=0.48\textwidth]{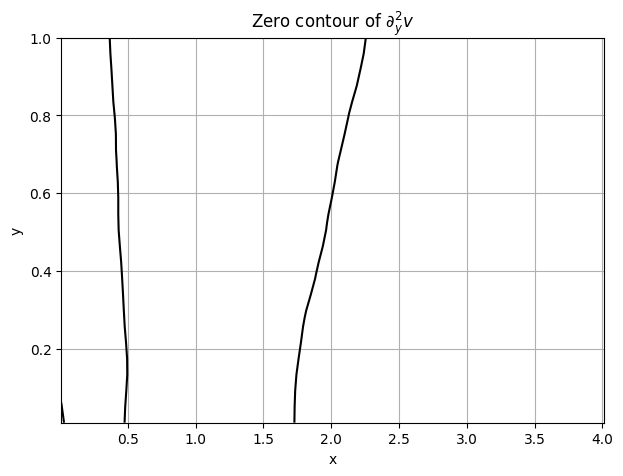}
\caption{Plot of $\partial_y^2 v(t_0,x,y)$ with $(n,M,h)=(100,50000,0.04)$} \label{fig:second-derivative-surface}
\end{figure}

\begin{figure}[H]
    \centering
    \begin{subfigure}[b]{0.48\textwidth}
        \centering
        \includegraphics[width=\textwidth]{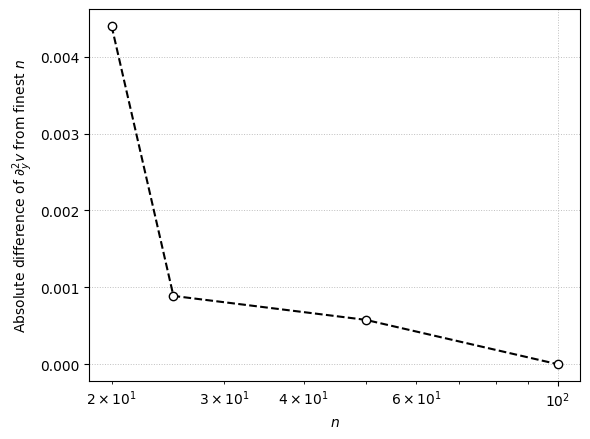}
        \caption{Varying $n$, with $(M,h)=(50000,0.04)$}
        \label{fig:convergence_n}
    \end{subfigure}
    \hfill 
    \begin{subfigure}[b]{0.48\textwidth}
        \centering
        \includegraphics[width=\textwidth]{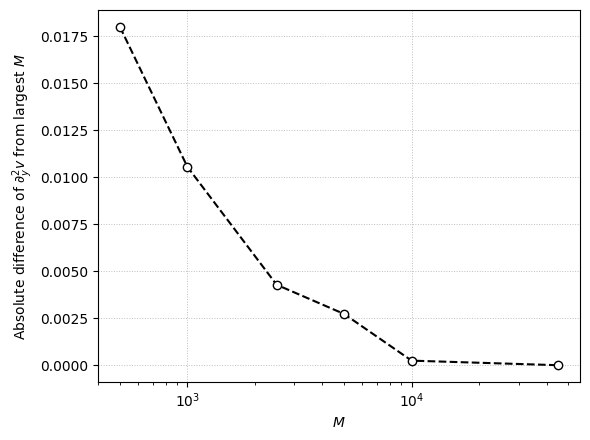}
        \caption{Varying $M$, with $(n,h)=(100,0.04)$}
        \label{fig:convergence_M}
    \end{subfigure}
    \\
    \begin{subfigure}[b]{0.48\textwidth}
        \centering
        \includegraphics[width=\textwidth]{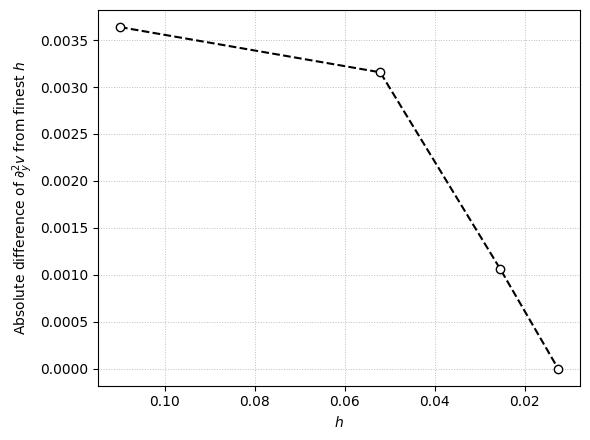}
        \caption{Varying $h$, with $(n,M)=(100,50000)$}
        \label{fig:convergence_h}
    \end{subfigure}
    \caption{Numerical convergence of $\partial_y^2 v(t_{0},x,y)|_{(x,y) = (1,\frac12)}$ under different parameters}
    \label{fig:convergence}
\end{figure}

Since the finite-difference approximation in \eqref{eq:finite-difference} may be susceptible to larger numerical errors due to the small denominator $h^2$, we perform an additional numerical convergence analysis. The results presented in \Cref{fig:convergence} demonstrate the convergence of the approximation in \eqref{eq:finite-difference} at $(x,y)=(1,\frac12)$ for various choices of $n$, $M$, and $h$.

Finally, we end this section by giving a heuristic discussion that illustrates that the set $\{\partial_{y}^{2}v=0\}$ may not be empty in general. 
Suppose that there exists a (implied volatility) function $\Sigma = \Sigma(t,x,y)$, not necessarily unique, such that the observed option price $\tilde{v}$ coincides with a Black-Scholes price with volatility $\Sigma$, i.e. 
\[
\tilde{v}(t,x,y) = v_{\mathrm{BS}}(t,x,y;\Sigma(t,x,y)),
\]
where $v_{\mathrm{BS}}$ denotes the Black-Scholes formula \cite{black1973pricing}.
In this context, $\Sigma$ can be interpreted as the implied volatility associated with observation $\tilde{v}$.
Formally applying the chain rule gives  
\[
\partial_y^2 v
= \partial_\Sigma^2 v_{\mathrm{BS}} \, (\partial_y \Sigma)^2
+ \partial_\Sigma v_{\mathrm{BS}} \, \partial_y^2 \Sigma.
\]
It is well known that $\partial_\Sigma^2 v_{\mathrm{BS}}$ (the so-called ``vomma'') can vanish for admissible Black-Scholes parameters.
Consequently, even if $\partial_y \Sigma \neq 0$, the first term may vanish. 
It suggests that the set $\{\partial_{y}^{2}v=0\}$ may indeed be nonempty, motivating a careful study of its topology to ensure that the reconstruction formula \eqref{eq:quadratic-solution} remains valid.

\section{Proof of \texorpdfstring{\Cref{eq:dvdy2}}{Theorem~\ref{eq:dvdy2}}}

For the put payoff $\Phi(x)=(K-x)_{+}$, the Feynman-Kac formula \eqref{eq:Feynman-Kac} becomes 
\begin{equation}
v(t,x,y) = e^{-r(T-t)}\bbE_{t,x,y}\left[ (K-X_{T})_{+} \right]. \label{eq:Feynman-Kac-put} 
\end{equation} 
It is readily seen that 
\begin{equation}
0 \le v(t,x,y) \le Ke^{-r(T-t)} \quad \text{for all $(t,x,y)\in[0,T]\times[0,\infty)\times[0,\infty)$.} \label{eq:uniform-bound}
\end{equation}
We begin by examining the boundary behavior of $v$: 

\begin{lemma}\label{lem:BC} 
For each $K>0$, let $v$ be the function defined by the Feynman-Kac formula \eqref{eq:Feynman-Kac-put}. At the left boundary, 
\begin{equation}
v(t,0,y)=Ke^{-r(T-t)} \quad \text{for all $(t,y)\in[0,T]\times[0,\infty)$.} \label{eq:left-BC} 
\end{equation}
whereas at the `right' boundary, 
\begin{equation}
\lim_{x\rightarrow\infty}v(t,x,y)=0 \quad \text{for all $(t,y)\in[0,T]\times[0,\infty)$.} \label{eq:right-BC} 
\end{equation}
\end{lemma} 

\begin{proof} 
Since $K-(K-X_{T})_{+}=\min\{X_{T},K\}\le X_{T}$, it follows from \Cref{rem:bound-x} that 
\begin{equation*}
0 \le Ke^{-r(T-t)} - v(t,x,y) = e^{-r(T-t)}\bbE_{t,x,y}\min\{X_{T},K\} \le e^{-r(T-t)}\bbE_{t,x,y}X_{T} \le x
\end{equation*}
for all $(t,x,y)\in[0,T]\times[0,\infty)\times[0,\infty)$. Taking $x=0$ yields \eqref{eq:left-BC}. 

On the other hand, for each $x>0$, applying It{\^{o}}'s formula to \eqref{eq:asset-price-sde}, we obtain 
\begin{equation*}
\log X_{T} = r(T-t) + \log x - \frac{1}{2}\int_{t}^{T} Y_{\tau}\,\rmd\tau + \int_{t}^{T}\sqrt{Y_{\tau}}\,\rmd W_{\tau}^{1}
\end{equation*}
with probability $1$. Since $Y$ is continuous and nonexplosive, so $\int_{t}^{T}Y_{\tau}\,\rmd\tau<\infty$ with probability $1$, therefore 
\begin{equation*}
Z := -\frac{1}{2}\int_{t}^{T} Y_{\tau}\,\rmd\tau + \int_{t}^{T}\sqrt{Y_{\tau}}\,\rmd W_{\tau}^{1} 
\end{equation*}
is well-defined and finite with probability $1$. Since the law of $Z$ is independent of $x$, consequently, 
\begin{equation*}
\begin{aligned}
0 &\le v(t,x,y) = e^{-r(T-t)}\int_{0}^{K}\mP_{t,x,y}(X_{T}\le k)\,\rmd k \\ 
&\le Ke^{-r(T-t)}\mP_{t,x,y}(X_{T}\le K) = Ke^{-r(T-t)}\mP_{t,y}\left( Z \le \log \frac{K}{x} - r(T-t) \right). 
\end{aligned}
\end{equation*}
Taking $x\rightarrow+\infty$ yields \eqref{eq:right-BC}. 
\end{proof} 

Let 
\begin{equation*}
G(x,y) := \frac{1}{2}\left(\begin{array}{cc} yx^{2} & \rho x\sqrt{y}f(y) \\ \rho x\sqrt{y}f(y) & f(y)^{2} \end{array}\right). 
\end{equation*}
Then $G(x,y)$ is a real symmetric matrix with eigenvalues 
\begin{equation*}
\frac{1}{4}\left[ f(y)^{2} + x^{2}y \pm\sqrt{(f(y)^{2}-x^{2}y)^{2}+4\rho^{2}f(y)^{2}x^{2}y} \right]. 
\end{equation*}
Since $\rho\in(-1,1)$ and $f(y)>0$ for all $y\in(0,\infty)$, both eigenvalues are strictly positive for all $(x,y)\in(0,\infty)\times(0,\infty)$.  
Consequently, under \Cref{assu:Feller}, we have 
\begin{equation*}
\begin{aligned}
& 2\nabla_{(x,y)}\cdot\left[G(x,y)\nabla_{(x,y)}v\right] = \nabla_{(x,y)}\cdot\left(\begin{array}{c} yx^{2}\partial_{x}v + \rho x\sqrt{y}f(y)\partial_{y}v \\ \rho x\sqrt{y}f(y)\partial_{x}v + f(y)^{2}\partial_{y}v \end{array}\right) \\ 
&\quad = yx^{2}\partial_{x}^{2}v + 2\rho x\sqrt{y}f(y)\partial_{x}\partial_{y}v + f(y)^{2}\partial_{y}^{2}v \\ 
&\qquad + 2xy\partial_{x}v + \rho\sqrt{y}f(y)\partial_{y}v + \rho x \overbrace{\partial_{y}(\sqrt{y}f(y))}^{\in C_{\rm loc}^{\alpha}([0,\infty))}\partial_{x}v + \overbrace{\partial_{y}(f(y)^{2})}^{\in C_{\rm loc}^{\alpha}([0,\infty))}\partial_{y}v. 
\end{aligned}
\end{equation*}
Then \eqref{eq:pde} can be rewritten as 
\begin{equation}
\begin{aligned}
& \partial_{t}v + \nabla_{(x,y)}\cdot\left[G(x,y)\nabla_{(x,y)}v\right] \\
&\quad = \left[xy-rx+ \frac{1}{2}\rho x \partial_{y}(\sqrt{y}f(y))\right]\partial_{x}v \\
&\qquad + \left[ \frac{1}{2}\rho\sqrt{y}f(y)-\kappa(\theta-y)+ \frac{1}{2}\partial_{y}(f(y)^{2}) \right] \partial_{y}v +rv
\end{aligned} \label{eq:pde-divergence-form}
\end{equation}
for all $(t,x,y)\in(0,T)\times(0,\infty)\times(0,\infty)$. Consequently, for any nonempty bounded open set $E$ satisfying $\overline{E}\subset(0,T)\times(0,\infty)\times(0,\infty)$, \eqref{eq:pde-divergence-form} yields 
\begin{equation*}
\left| \partial_{t}v + \nabla_{(x,y)}\cdot\left[G(x,y)\nabla_{(x,y)}v\right] \right| \le M_{E}\left( \abs{\nabla v} + \abs{v} \right) \quad \text{in $E$,} 
\end{equation*}
for some positive constant $M_{E}$, depending on $E$. Therefore, the unique continuation property for backward parabolic equations (see, e.g., \cite[Theorem~2(1)]{EFV2006DoublingCaloric}) implies that 
\begin{equation*}
v=0 \text{ in $(t_{1},t_{2})\times B_{r}((x_{0},y_{0}))$} \implies v=0 \text{ in $(t_{1},t_{2})\times B_{2r}((x_{0},y_{0}))$.}
\end{equation*}
provided that $(t_{1},t_{2})\times B_{2r}((x_{0},y_{0}))\subset E$. By the arbitrariness of $E$ and the continuity of $v$, we conclude that 
\begin{equation}
v=0 \text{ in $(t_{1},t_{2})\times B_{r}((x_{0},y_{0}))$} \implies v=0 \text{ in $(t_{1},t_{2})\times [0,\infty)\times[0,\infty)$.} \label{eq:UCP}
\end{equation} 
Motivated by the above observation, we establish \Cref{eq:dvdy2} by contradiction.

\begin{proof}[Proof of \Cref{eq:dvdy2}]
Suppose, to the contrary, that there exists an open (convex) set 
\begin{equation*}
E \subset \left\{(t,x,y)\in(0,T)\times(0,\infty)\times(0,\infty) : \partial^2_y v(t,x,y) = 0 \right\}.  
\end{equation*}
Since $E$ is open and 
\begin{equation*} 
v\in C_{\rm loc}^{0}([0,T]\times[0,\infty)\times[0,\infty)) \cap C_{\rm loc}^{1,2,2}((0,T)\times(0,\infty)\times(0,\infty)), 
\end{equation*} 
by the fundamental theorem of calculus, we obtain 
\begin{equation*}
v(t,x,y) = A(t,x) + B(t,x)y \quad \text{in $E$.} 
\end{equation*}
Substituting this ansatz into \eqref{eq:pde} yields 
\begin{equation} 
\begin{aligned}
0 &= \left(\partial_t A + y\partial_t B \right) + r x \left(\partial_x A + y\partial_x B \right) + \kappa (\theta - y) B \\
& \quad + \frac{1}{2} y x^2 \left(\partial_x^2 A + y \partial_x^2 B \right) + \rho \sqrt{y} x f(y) \partial_x B - r (A + B y) \quad \text{in $E$}. 
\end{aligned} \label{eq:proof3}
\end{equation}

\medskip 

\noindent\emph{Part~1.} We first consider the case where $f\in C^{2}((0,\infty))$ and $g$ is nowhere constant. Differentiating \eqref{eq:proof3} once and twice with respect to $y$ yields 
\begin{equation}
\begin{aligned}
0 &= \partial_{t}B + rx\partial_{x} B + \frac{1}{2}x^{2}\partial_{x}^{2}A + yx^{2}\partial_{x}^{2}B \\ 
&\quad + \left(\frac{1}{2}\rho y^{-\frac{1}{2}}f(y) + \rho\sqrt{y} f'(y) \right)x\partial_{x}B - (\kappa+r)B \quad \text{in $E$}. 
\end{aligned} \label{eq:proof1}
\end{equation}
and 
\begin{equation}
0 = x\partial_{x}(\partial_{x}B) + \left( -\frac{1}{4}\rho y^{-\frac{3}{2}}f(y) + \rho y^{-\frac{1}{2}}f'(y) + \rho\sqrt{y}f''(y)\right)\partial_{x}B \quad \text{in $E$.} \label{eq:ODE-Bx}
\end{equation} 
In particular, \eqref{eq:ODE-Bx} involves only the quantities $\partial_{x}B$ and $\partial_{x}^{2}B$, and all the coefficient are independent of $t$ and $x$. Therefore, \eqref{eq:ODE-Bx} can be viewed as an Euler-Cauchy ODE. 
Its general solution is given by 
\begin{equation*}
\partial_{x}B(t,x) = C_{1}(t)x^{g(y)} 
\end{equation*} 
where $g$ is the function defined in \eqref{eq:aux-g}. Since $g$ is nowhere constant, then 
\begin{equation*}
\partial_{x}B=0 \quad \text{in $E$.}
\end{equation*}
In other words, $B$ is independent of $x$ and then \eqref{eq:proof1} implies 
\begin{equation}
\begin{aligned}
0 &= B' - (\kappa+r)B + \frac{1}{2}x^{2}\partial_{x}^{2}A 
\end{aligned} \label{eq:proof2}
\end{equation}
where we denote $B=B(t)$ and $B'(t)=\partial_{t}B$. This shows that $x^{2}\partial_{x}^{2}A$ is independent of $x$. Consequently, the variables in $\partial_{x}^{2}A$ can be separated as 
\begin{equation*}
\partial_{x}^{2}A(t,x) = -a_{1}(t)x^{-2}
\end{equation*}
for some function $a_{1}=a_{1}(t)$. Therefore, the general form of $A$ is 
\begin{equation*}
A(t,x) = a_{1}(t)\log x + a_{2}(t)x + a_{3}(t) 
\end{equation*} 
for some functions $a_{2}=a_{2}(t)$ and $a_{3}=a_{3}(t)$.  
Consequently, \eqref{eq:proof3} reduces to
\begin{equation} 
\begin{aligned}
0 &= \partial_t A + y B'(t) + r x \partial_x A + \kappa (\theta - y) B(t) + \frac{1}{2} y x^2 \partial_x^2 A - r (A + B(t) y) \\ 
&= a_{1}'(t)\log x + a_{2}'(t)x + a_{3}'(t) + yB'(t) + rx(a_{1}(t)x^{-1} + \cancel{a_{2}(t)}) \\ 
&\quad + \kappa(\theta-y)B(t) - \frac{1}{2}ya_{1}(t) - r(a_{1}(t)\log x + \cancel{a_{2}(t)x} + a_{3}(t) + B(t)y). 
\end{aligned} \label{eq:proof4} 
\end{equation}
Note that $\{1,\log x,x\}$ is a linearly independent set, so we can compare the corresponding coefficients. 
Comparing the coefficients of $x$ gives 
\begin{equation*}
a_{2}'(t)=0. 
\end{equation*}
Comparing the coefficients of $\log x$ gives $a_{1}'(t) - ra_{1}(t) = 0$, an ODE with general solution 
\begin{equation*}
a_{1}(t) = 2c_{1} e^{rt} \quad \text{for some constant $c_{1}$.} 
\end{equation*}
Consequently, \eqref{eq:proof2} reduces to the ODE $B' - (\kappa+r)B = c_{1} e^{rt}$. Multiplying by $e^{-(\kappa+r)t}$ gives 
\begin{equation*}
(Be^{-(\kappa+r)t})'= B'e^{-(\kappa+r)t} -(\kappa+r)Be^{-(\kappa+r)t} = c_{1}e^{-\kappa t}, 
\end{equation*}
which leads to the general form 
\begin{equation*}
B(t) = -\frac{c_{1}}{\kappa}e^{rt} + c_{2}e^{(\kappa+r)t} \quad \text{for some constant $c_{2}$.} 
\end{equation*} 
Now we reduce \eqref{eq:proof4} to 
\begin{equation*} 
\begin{aligned}
0 &= \cancel{2rc_{1}e^{rt}\log x} + a_{3}'(t) + y\left(-\frac{c_{1}r}{\kappa}e^{rt}+c_{2}(\kappa+r)e^{(\kappa+r)t}\right) + 2rc_{1}e^{rt} \\ 
&\quad + \kappa(\theta-y)B(t) - yc_{1}e^{rt} - r(\cancel{2c_{1}e^{rt}\log x} + a_{3}(t) + B(t)y) \\ 
&= a_{3}'(t) - ra_{3}(t) + 2rc_{1}e^{rt} +\kappa\theta B(t) \\
&\quad + y\left(-c_{1}\frac{\kappa+r}{\kappa}e^{rt}+c_{2}(\kappa+r)e^{(\kappa+r)t} -(\kappa+r)B(t) \right) \\ 
&= a_{3}'(t) - ra_{3}(t) + (2r-\theta)c_{1}e^{rt} + c_{2}\kappa\theta e^{(\kappa+r)t} 
\end{aligned} 
\end{equation*} 
that is, the $y$-dependent terms cancel out: 
\begin{equation}
(a_{3}(t)e^{-rt})' = e^{-rt}\left( a_{3}'(t) - ra_{3}(t)\right) = (\theta-2r)c_{1} - c_{2}\kappa\theta e^{\kappa t}, \label{eq:proof5} 
\end{equation}
yielding the following general form of $a_{3}$: 
\begin{equation*}
a_{3}(t) = (\theta-2r)c_{1}te^{rt} - c_{2}\theta e^{(\kappa+r)t} + c_{3}e^{rt} \quad \text{for some constant $c_{3}$.} 
\end{equation*}
Therefore, we obtain 
\begin{equation*}
\begin{aligned}
v(t,x,y) &= 2c_{1} e^{rt}\log x + a_{2}x + (\theta-2r)c_{1}te^{rt} - c_{2}\theta e^{(\kappa+r)t} + c_{3}e^{rt} \\
&\quad + \left( -\frac{c_{1}}{\kappa}e^{rt} + c_{2}e^{(\kappa+r)t} \right)y \quad \text{for all $(t,x,y)\in E$.} 
\end{aligned}
\end{equation*}
Note that 
\begin{equation*}
2c_{1} e^{rt}\log x + a_{2}x + (\theta-2r)c_{1}te^{rt} - c_{2}\theta e^{(\kappa+r)t} + c_{3}e^{rt} + \left( -\frac{c_{1}}{\kappa}e^{rt} + c_{2}e^{(\kappa+r)t} \right)y 
\end{equation*}
satisfies \eqref{eq:pde} in $(0,T)\times(0,\infty)\times(0,\infty)$. Therefore, by the unique continuation property \eqref{eq:UCP}, we have 
\begin{equation*}
\begin{aligned}
v(t,x,y) &= 2c_{1} e^{rt}\log x + a_{2}x + (\theta-2r)c_{1}te^{rt} - c_{2}\theta e^{(\kappa+r)t} + c_{3}e^{rt} \\
&\quad + \left( -\frac{c_{1}}{\kappa}e^{rt} + c_{2}e^{(\kappa+r)t} \right)y \quad \text{for all $(t,x,y)\in (t_{1},t_{2})\times(0,\infty)\times[0,\infty)$} 
\end{aligned} 
\end{equation*}
provided $(t_{1},t_{2})\times B_{r}((x_{0},y_{0}))\subset E$. By the continuity of $v$ and the uniform bound \eqref{eq:uniform-bound}, $c_{1}=0$ and $a_{2}=0$. Consequently, 
\begin{equation*}
\begin{aligned}
v(t,x,y) &=  - c_{2}\theta e^{(\kappa+r)t} + c_{3}e^{rt} + c_{2}e^{(\kappa+r)t}y  
\end{aligned} 
\end{equation*}
for all $(t,x,y)\in (t_{1},t_{2})\times[0,\infty)\times[0,\infty)$, which contradicts \Cref{lem:BC}.

\medskip 

\noindent\emph{Part~2.} We now consider the case when $\rho=0$. In this case, \eqref{eq:proof3} writes 
\begin{equation} 
\begin{aligned}
0 &= \left(\partial_t A + y\partial_t B \right) + r x \left(\partial_x A + y\partial_x B \right) + \kappa (\theta - y) B \\
& \quad + \frac{1}{2} y x^2 \left(\partial_x^2 A + y \partial_x^2 B \right) - r (A + B y) \quad \text{in $E$}. 
\end{aligned} \label{eq:proof3-rho0}
\end{equation}
Viewing \eqref{eq:proof3-rho0} as a polynomial in $y$, we compare the coefficients of $y^{2}$ to obtain $\partial_{x}^{2}B = 0$, and thus 
\begin{equation*}
B(t,x) = b_{1}(t)x + b_{2}(t) 
\end{equation*}
for some $C^{1}$ functions $b_{1}$ and $b_{2}$. Comparing the coefficients of $y^{1}$, we obtain 
\begin{equation*}
\begin{aligned}
0 &= \partial_{t}B + rx\partial_{x}B - (\kappa+r) B + \frac{1}{2}x^{2}\partial_{x}^{2}A \\ 
&= \left( b_{1}'(t)- \kappa b_{1}(t)\right) x + b_{2}'(t) - (\kappa+r) b_{2}(t) + \frac{1}{2}x^{2}\partial_{x}^{2}A. 
\end{aligned}
\end{equation*}
Hence, 
\begin{equation*}
\begin{aligned}
\partial_{x}^{2}A = -2\left(b_{1}'(t) - \kappa b_{1}(t)\right) x^{-1} -2 \left( b_{2}'(t) - (\kappa+r) b_{2}(t)\right)x^{-2}. 
\end{aligned}
\end{equation*}
Integrating with respect to $x$, we obtain 
\begin{equation*}
\partial_{x}A = -2\left(b_{1}'(t) - \kappa b_{1}(t)\right) \log x + 2 \left( b_{2}'(t) - (\kappa+r) b_{2}(t)\right)x^{-1} + b_{3}(t) 
\end{equation*}
for some function $b_{3}$. Further integrating with respect to $x$, we obtain 
\begin{equation*}
\begin{aligned}
A &= -2\left(b_{1}'(t) - \kappa b_{1}(t)\right) x(\log x-1) + 2 \left( b_{2}'(t) - (\kappa+r) b_{2}(t)\right)\log x + b_{3}(t)x + b_{4}(t) \\ 
&= -2\left(b_{1}'(t) - \kappa b_{1}(t)\right) x\log x + 2 \left( b_{2}'(t) - (\kappa+r) b_{2}(t)\right)\log x \\ 
&\quad +2\left(b_{1}'(t) - \kappa b_{1}(t) + \frac{1}{2}b_{3}(t)\right)x + b_{4}(t) 
\end{aligned}
\end{equation*}
for some function $b_{4}$. 
Since 
\begin{equation*}
\begin{aligned}
x\partial_{x}A - A &= - 2 \left( b_{2}'(t) - (\kappa+r) b_{2}(t)\right)\log x -2\left(b_{1}'(t) - \kappa b_{1}(t) \right)x \\ 
&\quad + 2\left(b_{2}'(t) - (\kappa+r)b_{2}(t)\right) - b_{4}(t), 
\end{aligned}
\end{equation*}
comparing the constant terms (i.e., coefficients of $y^{0}$), we obtain 
\begin{equation}
\begin{aligned}
0 &= \partial_{t}A + rx\partial_{x}A - rA + \kappa\theta B \\ 
&= -2\left( \left[b_{1}'(t) - \kappa b_{1}(t)\right]' \right) x\log x \\
&\quad + 2 \left( \left[b_{2}'(t) - (\kappa+r) b_{2}(t)\right]' - r\left[b_{2}'(t) - (\kappa+r) b_{2}(t)\right] \right)\log x \\ 
&\quad +2\left( \left[b_{1}'(t) - \kappa b_{1}(t)\right]' -r\left[b_{1}'(t) - \kappa b_{1}(t)\right] + \frac{1}{2}b_{3}'(t) + \frac{1}{2}\kappa\theta b_{1}(t) \right)x \\
& \quad + b_{4}'(t) -rb_{4}(t) + 2r(b_{2}'(t) - (\kappa+r)b_{2}(t)) + \kappa\theta b_{2}(t) 
\end{aligned} \label{eq:to-compare}
\end{equation}
Note that $\{x\log x,\log x,x,1\}$ forms a linearly independent set. Comparing the coefficients of $x\log x$ in \eqref{eq:to-compare}, we find that $b_{1}'(t) - \kappa b_{1}(t)$ is constant, consequently,  
\begin{equation*}
b_{1}(t) = c_{1}e^{\kappa t} + c_{2}
\end{equation*}
for some constants $c_{1}$ and $c_{2}$. Comparing the coefficients of $\log x$ in \eqref{eq:to-compare}, we find that $e^{-rt}\left[b_{2}'(t) - (\kappa+r) b_{2}(t)\right]$ is constant, consequently, 
\begin{equation*} 
b_{2}(t) = c_{3}e^{rt} + c_{4}e^{(\kappa+r)t}. 
\end{equation*} 
for some constants $c_{3}$ and $c_{4}$. At this point, we reach 
\begin{equation*}
B(t,x) = \left(c_{1}e^{\kappa t} + c_{2}\right)x + c_{3}e^{rt} + c_{4}e^{(\kappa+r)t}. 
\end{equation*}
Comparing the coefficients of $x$ in \eqref{eq:to-compare}, we find that 
\begin{equation*}
\begin{aligned}
b_{3}'(t) &= 2r\left[b_{1}'(t) - \kappa b_{1}(t)\right] - \kappa\theta b_{1}(t) \\ 
&\quad = - \kappa\theta c_{1}e^{\kappa t} -\kappa (2r+\theta)c_{2}, 
\end{aligned}
\end{equation*}
consequently, 
\begin{equation*}
b_{3}(t) = - \theta c_{1}e^{\kappa t} -\kappa (2r+\theta)c_{2}t + c_{5}
\end{equation*}
for some constant $c_{5}$. Comparing the remaining terms in \eqref{eq:to-compare}, we find that 
\begin{equation*}
b_{4}'(t) - rb_{4}(t) = -2r(b_{2}'(t) - (\kappa+r)b_{2}(t)) - \kappa\theta b_{2}(t) = \kappa(2r-\theta)c_{3}e^{rt} - \kappa\theta c_{4}e^{(\kappa+r)t}. 
\end{equation*}
Consequently, 
\begin{equation*}
b_{4}(t) = \kappa(2r-\theta)c_{3}te^{rt} - \theta c_{4}e^{(\kappa+r)t} + c_{6}e^{rt}. 
\end{equation*}
At this point, we reach 
\begin{equation*}
\begin{aligned}
A(t,x) &= -2\left(b_{1}'(t) - \kappa b_{1}(t)\right) x\log x + 2 \left( b_{2}'(t) - (\kappa+r) b_{2}(t)\right)\log x \\ 
&\quad +2\left(b_{1}'(t) - \kappa b_{1}(t) + \frac{1}{2}b_{3}(t)\right)x + b_{4}(t) \\ 
&= 2\kappa c_{2}x\log x - 2\kappa c_{3}e^{rt}\log x - (2\kappa c_{2} + \theta c_{1}e^{\kappa t} + \kappa(2r+\theta)c_{2}t - c_{5}) x \\ 
&\quad +\kappa(2r-\theta)c_{3}te^{rt} - \theta c_{4}e^{(\kappa+r)t} + c_{6}e^{rt}. 
\end{aligned}
\end{equation*}
Combining the above arguments, we conclude that 
\begin{equation}
\begin{aligned}
v(t,x,y) &= 2\kappa c_{2}x\log x - 2\kappa c_{3}e^{rt}\log x - (2\kappa c_{2} + \theta c_{1}e^{\kappa t} + \kappa(2r+\theta)c_{2}t - c_{5}) x \\ 
&\quad +\kappa(2r-\theta)c_{3}te^{rt} - \theta c_{4}e^{(\kappa+r)t} + c_{6}e^{rt} \\ 
&\quad + \left[ \left(c_{1}e^{\kappa t} + c_{2}\right)x + c_{3}e^{rt} + c_{4}e^{(\kappa+r)t} \right] y \quad \text{in $E$.} 
\end{aligned} \label{eq:to-contradict1} 
\end{equation}
Note that the right hand side of \eqref{eq:to-contradict1} satisfies \eqref{eq:pde} in $(0,T)\times(0,\infty)\times(0,\infty)$. Therefore, by the unique continuation property \eqref{eq:UCP}, we have the identity \eqref{eq:to-contradict1} holds true in $(t_{1},t_{2})\times(0,\infty)\times[0,\infty)$, provided $(t_{1},t_{2})\times B_{r}((x_{0},y_{0}))\subset E$.

By the continuity of $v$ and the uniform bound \eqref{eq:uniform-bound}, the coefficients of the $x\log x$, $\log x$, and $x$ terms to vanish, then $c_{1}=c_{2}=c_{3}=c_{5}=0$. Consequently, 
\begin{equation}
v(t,x,y) = - \theta c_{4}e^{(\kappa+r)t} + c_{6}e^{rt} + c_{4}e^{(\kappa+r)t}y
\end{equation}
for all $(t,x,y)\in(t_{1},t_{2})\times[0,\infty)\times[0,\infty)$, which contradicts \Cref{lem:BC}. 
\end{proof}

\section{Financial interpretations\label{sec:financial-interpretations}}

The main purpose of this section is to provide a brief financial interpretation of the model \eqref{eq:pde} through a heuristic derivation. For a rigorous mathematical treatment, we refer to \cite{BKX12HestonProof}. 
Suppose there is another European option $u$ that differs from $v$ only in its strike price. Consider the self-financing portfolio 
\begin{equation}
\Pi_{t} = v(t,X_{t},Y_{t}) - \triangle_{t} X_{t} - \Gamma_{t} u(t,X_{t},Y_{t}).
\end{equation}
Let $\mL = \partial_t + \frac{1}{2}yx^2\partial^2_x + \rho{x}\sqrt{y}f(y)\partial_x \partial_y + \frac{1}{2}f(y)^2 \partial^2_y$. By It\^{o}'s lemma, we formally obtain 
\begin{equation}
    \rmd \Pi_t = (\mL v - \Gamma_t \mL u) \rmd t + (\partial_x v - \triangle_t - \Gamma_t \partial_x u) \rmd X_{t} + (\partial_y v - \Gamma_t \partial_y u) \rmd Y_{t}.
\end{equation}
Assuming $\partial_y u \neq 0$ and $\partial_y v \neq 0$, choosing $\Gamma_t = \partial_y v / \partial_y u$ and $\triangle_t = \partial_x v - \Gamma_t \partial_x u$ eliminates both sources of randomness. Imposing the condition $\rmd \Pi_t = r \Pi_t \rmd t$, we obtain
\begin{equation}
\label{eq:replication-pde}
    \frac{rv - \mL v - rx \partial_x v}{\partial_y v} = \frac{ru - \mL u - rx\partial_x u}{\partial_y u}.
\end{equation} 
Since the options $u$ and $v$ can be chosen arbitrarily, both sides equal a common function $\alpha(t,x,y)$. 
However, the no-arbitrage condition under the framework of \eqref{eq:replication-pde} does not uniquely specify the functional form of $\alpha(t,x,y)$. This reflects the fact that the market is incomplete: since the variance process is not a traded asset, no-arbitrage does not determine its risk-neutral drift. An additional assumption on the variance risk premium is therefore required to determine its specific form.

\cite{heston1993closed} introduced a variance risk premium term $\lambda(t,x,y)$, so that the risk-neutral drift of the variance process takes the form 
\[
\alpha(t,x,y)=\tilde{\kappa}(\tilde{\theta}-y)-\lambda(t,x,y), 
\] 
where $\tilde{\kappa}$ and $\tilde{\theta}$ now denote the parameters of the variance process under the physical measure. 
For tractability, Heston further considered the specification $\lambda(t,x,y)=\lambda_0 y$ on $[0,T]\times(0,\infty)^2$. The empirical evidence in \cite{BK03DeltaHedge,WC09VarianceRiskPremia,lamoureux1993forecasting} supports a nonzero negative variance risk premium, which corresponds to $\lambda_0\in(-\tilde{\kappa},0)$ under this convention. 
Setting the risk-neutral parameters 
\begin{equation*}
\kappa=\tilde{\kappa}+\lambda_0 ,\quad \theta=\tilde{\kappa}\tilde{\theta}/(\tilde{\kappa}+\lambda_0), 
\end{equation*}
we recover \eqref{eq:pde}. 
Since the variance risk premium affects only the drift coefficient and not the diffusion coefficients, the recovered $f$ in \Cref{cor:IP} remains unchanged under the change of measure.

\section{Conclusion}

This paper establishes a uniqueness result for the inverse problem of recovering the functional form of the diffusion coefficient of a variance process from partial observations. The result relies on the unique continuation property for backward parabolic equations and applies to a broad class of stochastic volatility models, including the Heston model \cite{heston1993closed} with $\rho = 0$, and the GARCH diffusion model introduced in \cite{wu2012warrant}. 
In particular, the diffusion coefficient of variance process is uniquely determined and can be explicitly recovered through \eqref{eq:quadratic-solution} in a neighborhood of any point where $\partial_y^2v\neq 0$.
\Cref{eq:dvdy2} further states that the set $\{\partial_y^2v=0\}$ has empty interior, while numerical results demonstrate that $\{\partial_y^2v=0\}$ can be nonempty.
An interesting direction for future research is to determine whether this set has measure zero. 
Nevertheless, by continuity, non-degeneracy at any given point persists in a neighborhood of that point, ensuring local recovery of the diffusion coefficient through \eqref{eq:quadratic-solution}.

Several limitations of the present framework should be noted. First, the parameters $\kappa$ and $\theta$ are assumed to be known and correspond to risk-neutral model parameters. Second, the variance process is latent and cannot generally be observed directly, so observations indexed by the variance variable $y$ represent an idealized data setting. Finally, the identification problem for the Heston model with $\rho\neq 0$ remains open.

\end{sloppypar}

\bibliographystyle{custom}
\bibliography{ref}

\begin{thebibliography}{WMW12}

\bibitem[BK03]{BK03DeltaHedge}
G.~Bakshi and N.~Kapadia.
\newblock Delta-hedged gains and the negative market volatility risk premium.
\newblock {\em
  \href{https://mathscinet.ams.org/mathscinet/serials/profile?journalId=8546}{Rev.
  Financ. Stud.}}, 16(2):527--566, 2003.
\newblock \href{https://doi.org/10.1093/rfs/hhg002}{doi:10.1093/rfs/hhg002}.

\bibitem[Bau13]{Baumeister2013Finance}
J.~Baumeister.
\newblock Inverse problems in finance.
\newblock In {\em Recent developments in computational finance}, volume~14 of
  {\em Interdiscip. Math. Sci.}, pages 81--157. World Scientific Publishing Co.
  Pte. Ltd., Hackensack, NJ, 2013.
\newblock
  \href{https://mathscinet.ams.org/mathscinet/article?mr=3288635}{MR3288635},
  \href{https://zbmath.org/1282.91372}{Zbl:1282.91372},
  \href{https://doi.org/10.1142/9789814436434_0003}{doi:10.1142/9789814436434\_0003}.

\bibitem[BKX12]{BKX12HestonProof}
E.~Bayraktar, C.~Kardaras, and H.~Xing.
\newblock Valuation equations for stochastic volatility models.
\newblock {\em SIAM J. Financial Math.}, 3(1):351--373, 2012.
\newblock
  \href{https://mathscinet.ams.org/mathscinet/article?mr=2968038}{MR2968038},
  \href{https://zbmath.org/1255.91125}{Zbl:1255.91125},
  \href{https://doi.org/10.1137/110842302}{doi:10.1137/110842302},
  \href{https://arxiv.org/abs/1004.3299}{\texttt{arXiv:1004.3299}}.

\bibitem[BS73]{black1973pricing}
F.~Black and M.~Scholes.
\newblock The pricing of options and corporate liabilities.
\newblock {\em J. Polit. Econ.}, 81(3):637--654, 1973.
\newblock
  \href{https://mathscinet.ams.org/mathscinet/article?mr=3363443}{MR3363443},
  \href{https://zbmath.org/1092.91524}{Zbl:1092.91524},
  \href{https://doi.org/10.1086/260062}{doi:10.1086/260062}.

\bibitem[CW09]{WC09VarianceRiskPremia}
P.~Carr and L.~Wu.
\newblock Variance risk premiums.
\newblock {\em
  \href{https://mathscinet.ams.org/mathscinet/serials/profile?journalId=8546}{Rev.
  Financ. Stud.}}, 22(3):1311--1341, 2009.
\newblock \href{https://doi.org/10.1093/rfs/hhn038}{doi:10.1093/rfs/hhn038}.

\bibitem[Cox96]{cox1975notes}
J.~Cox.
\newblock The constant elasticity of variance option pricing model.
\newblock {\em J. Portf. Manage.}, 23(5):15--17, 1996.
\newblock
  \href{https://doi.org/10.3905/jpm.1996.015}{doi:10.3905/jpm.1996.015}.

\bibitem[DK94]{derman1994riding}
E.~Derman and I.~Kani.
\newblock Riding on a smile.
\newblock {\em Risk}, 7(2):32--39, 1994.

\bibitem[DM16]{derman2016volatility}
Emanuel Derman and Michael~B Miller.
\newblock {\em The volatility smile}.
\newblock John Wiley \& Sons, 2016.
\newblock
  \href{https://doi.org/10.1002/9781119289258}{doi:10.1002/9781119289258}.

\bibitem[Dup94]{Dupire1994BS}
B.~Dupire.
\newblock Pricing with a smile.
\newblock {\em Risk}, 7:18--20, 1994.

\bibitem[DH14]{DH14BlackScholes}
B.~D{\"u}ring and C.~Heuer.
\newblock High-order compact schemes for {B}lack-{S}choles basket options.
\newblock In {\em Progress in Industrial Mathematics at ECMI 2014}, volume~22
  of {\em Mathematics in Industry}. Springer, Cham, 2014.
\newblock
  \href{https://doi.org/10.1007/978-3-319-23413-7_152}{doi:10.1007/978-3-319-23413-7\_152},
  \href{https://arxiv.org/abs/1505.07613}{\texttt{arXiv:1505.07613}}.

\bibitem[ET09]{ET09BlackScholes}
E.~Ekstr{\"o}m and J.~Tysk.
\newblock Bubbles, convexity and the {B}lack-{S}choles equation.
\newblock {\em Ann. Appl. Probab.}, 19(4):1369--1384, 2009.
\newblock
  \href{https://mathscinet.ams.org/mathscinet/article?mr=2538074}{MR2538074},
  \href{https://zbmath.org/1219.91138}{Zbl:1219.91138},
  \href{https://doi.org/10.1214/08-AAP579}{doi:10.1214/08-AAP579},
  \href{https://arxiv.org/abs/0908.4468}{\texttt{arXiv:0908.4468}}.

\bibitem[ET10]{ET10HestonProof}
E.~Ekstr{\"o}m and J.~Tysk.
\newblock The {B}lack-{S}choles equation in stochastic volatility models.
\newblock {\em J. Math. Anal. Appl.}, 368(2):498--507, 2010.
\newblock
  \href{https://mathscinet.ams.org/mathscinet/article?mr=2643818}{MR2643818},
  \href{https://zbmath.org/1188.91200}{Zbl:1188.91200},
  \href{https://doi.org/10.1016/j.jmaa.2010.04.014}{doi:10.1016/j.jmaa.2010.04.014}.

\bibitem[EFV06]{EFV2006DoublingCaloric}
L.~Escauriaza, F.~J. Fern{\'a}ndez, and S.~Vessella.
\newblock Doubling properties of caloric functions.
\newblock {\em Appl. Anal.}, 85(1--3):205--223, 2006.
\newblock
  \href{https://mathscinet.ams.org/mathscinet/article?mr=2198840}{MR2198840},
  \href{https://zbmath.org/1090.35050}{Zbl:1090.35050},
  \href{https://doi.org/10.1080/00036810500277082}{doi:10.1080/00036810500277082},
  \href{https://arxiv.org/abs/math/0611462}{\texttt{arXiv:math/0611462}}.

\bibitem[Hes93]{heston1993closed}
S.~L. Heston.
\newblock A closed-form solution for options with stochastic volatility with
  applications to bond and currency options.
\newblock {\em Rev. Financ. Stud.}, 6(2):327--343, 1993.
\newblock
  \href{https://mathscinet.ams.org/mathscinet/article?mr=3929676}{MR3929676},
  \href{https://zbmath.org/1384.35131}{Zbl:1384.35131},
  \href{https://doi.org/10.1093/rfs/6.2.327}{doi:10.1093/rfs/6.2.327}.

\bibitem[KP92]{KP1992NumericalSDE}
P.~E. Kloeden and E.~Platen.
\newblock {\em Numerical solution of stochastic differential equations},
  volume~23 of {\em Appl. Math. (N. Y.)}.
\newblock Springer-Verlag, Berlin, 1992.
\newblock
  \href{https://mathscinet.ams.org/mathscinet/article?mr=1214374}{MR1214374},
  \href{https://zbmath.org/0752.60043}{Zbl:0752.60043},
  \href{https://doi.org/10.1007/978-3-662-12616-5}{doi:10.1007/978-3-662-12616-5}.

\bibitem[KK26]{KK26BSBayesian}
P.~E. Kow and P.-Z. Kow.
\newblock On recovering time-dependent volatility from option prices: {A}n
  infinite-dimensional (functional) {B}ayesian approach.
\newblock {\em Inverse Probl. Imaging.}, 2026.
\newblock
  \href{http://dx.doi.org/10.3934/ipi.2026070}{doi:10.3934/ipi.2026070}.

\bibitem[LL93]{lamoureux1993forecasting}
C.~G. Lamoureux and W.~D. Lastrapes.
\newblock Forecasting stock-return variance: Toward an understanding of
  stochastic implied volatilities.
\newblock {\em
  \href{https://mathscinet.ams.org/mathscinet/serials/profile?journalId=8546}{Rev.
  Financ. Stud.}}, 6(2):293--326, 1993.
\newblock \href{https://doi.org/10.1093/rfs/6.2.293}{doi:10.1093/rfs/6.2.293}.

\bibitem[Mar55]{Maruyama1955}
G.~Maruyama.
\newblock Continuous {M}arkov processes and stochastic equations.
\newblock {\em Rend. Circ. Mat. Palermo (2)}, 4:48--90, 1955.
\newblock
  \href{https://mathscinet.ams.org/mathscinet/article?mr=71666}{MR0071666},
  \href{https://zbmath.org/0053.40901}{Zbl:0053.40901},
  \href{https://doi.org/10.1007/BF02846028}{doi:10.1007/BF02846028}.

\bibitem[Mil74]{mil1975approximate}
G.~N. Mil'shtejn.
\newblock Approximate integration of stochastic differential equations.
\newblock {\em Theory Probab. Appl.}, 19(3):557--562, 1974.
\newblock \href{https://zbmath.org/0314.60039}{Zbl:0314.60039},
  \href{https://doi.org/10.1137/1119062}{doi:doi.org/10.1137/1119062}.
  Translation from Teor. Verojatnost. i Primenen. 19 (1974), 583--588
  (\href{https://mathscinet.ams.org/mathscinet/article?mr=356225}{MR0356225},
  \href{https://www.mathnet.ru/eng/tvp2929}{Mi tvp2929}).

\bibitem[WMW12]{wu2012warrant}
X.-Y. Wu, C.-Q. Ma, and S.-Y. Wang.
\newblock Warrant pricing under {G}{A}{R}{C}{H} diffusion model.
\newblock {\em Econ. Model.}, 29(6):2237--2244, 2012.
\newblock
  \href{https://doi.org/10.1016/j.econmod.2012.06.020}{doi:10.1016/j.econmod.2012.06.020}.

\end{thebibliography}
\end{document}